\documentclass{article}

\usepackage{arxiv}

\usepackage[utf8]{inputenc} 
\usepackage[T1]{fontenc}    
\usepackage{hyperref}       
\usepackage{url}            
\usepackage{booktabs}       
\usepackage{amsfonts}       
\usepackage{nicefrac}       
\usepackage{microtype}      
\usepackage{amsmath}
\usepackage{amsthm}
\usepackage{cleveref}       
\usepackage{lipsum}         
\usepackage{graphicx}
\usepackage{natbib}
\usepackage{doi}
\usepackage{enumitem}
\usepackage{pgfplots}
\usepackage{tabularray}
\usepackage{filecontents}
\usepackage{multirow}
\usepackage{subcaption}
\usepackage{caption}
\usepackage{float}
\usepackage{algorithm}
\usepackage{algorithmic}

\newtheorem{definition}{Definition}
\newtheorem{theorem}{Theorem}
\newtheorem{lemma}{Lemma}
\newtheorem{remark}{Remark}

\newcommand{\inner}[2]{\left(#1,#2\right)_{\Omega}}

\title{Well-posed boundary conditions for the Two-Dimensional Serre Equations}

\newif\ifuniqueAffiliation
\uniqueAffiliationtrue

\ifuniqueAffiliation 
\author{ Kenny Wiratama\\
	Department of Mathematical Sciences\\
	Ulsan National Institute of Science and Technology\\
	Ulsan, South Korea \\
	\texttt{kenny.wiratama@unist.ac.kr} \\
	\And
	Kenneth Duru \\
	Department of Mathematical Sciences\\
	The University of Texas at El Paso\\
	El Paso, Texas, United States of America \\
    \\
    \And
    Stephen Roberts \\
    Mathematical Sciences Institute \\
    The Australian National University \\
    Australian Capital Territory, Australia \\
    \And
    Yunho Kim \\
	Department of Mathematical Sciences\\
	Ulsan National Institute of Science and Technology\\
	Ulsan, South Korea \\
}
\else
\usepackage{authblk}

\newbox{\orcid}\sbox{\orcid}{\includegraphics[scale=0.06]{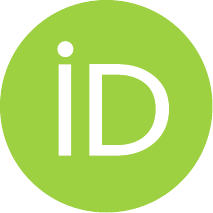}} 
\author[1]{%
	\href{https://orcid.org/0000-0000-0000-0000}{\usebox{\orcid}\hspace{1mm}David S.~Hippocampus\thanks{\texttt{hippo@cs.cranberry-lemon.edu}}}%
}
\author[1,2]{%
	\href{https://orcid.org/0000-0000-0000-0000}{\usebox{\orcid}\hspace{1mm}Elias D.~Striatum\thanks{\texttt{stariate@ee.mount-sheikh.edu}}}%
}
\affil[1]{Department of Computer Science, Cranberry-Lemon University, Pittsburgh, PA 15213}
\affil[2]{Department of Electrical Engineering, Mount-Sheikh University, Santa Narimana, Levand}
\fi

\renewcommand{\shorttitle}{Well-posed BCs for the 2D Serre Equations}

\hypersetup{
pdftitle={Well-posed boundary conditions for the Two-Dimensional Serre Equations},
pdfsubject={MSC 35G46, 35B35, 76B15},
pdfauthor={Kenny Wiratama, Kenneth Duru, Yunho Kim},
pdfkeywords={Serre equations, well-posedness, boundary conditions, dispersive waves}
}

\begin{document}

\maketitle

\begin{abstract}
We derive a class of well-posed boundary conditions (BCs) for the linearized Serre equations in 2D in a general bounded domain. A modal analysis in Fourier-Laplace space is first used to determine the number of BCs required for well-posedness. The energy method is then employed to derive the forms of the BCs.
\end{abstract}

\keywords{Serre equations, well-posedness, boundary conditions, dispersive waves}

\noindent\textbf{MSC codes}\enspace 35G46, 35B35, 76B15\par

\section{Introduction}

The propagation of free surface water waves is governed by the inviscid Euler equations, which are difficult to solve directly since the evolving fluid domain must be determined as part of the solution subject to nonlinear kinematic and dynamic boundary conditions on the surface \cite{nicholls2007boundary}. This has motivated the development of approximate models for different wave regimes, including the classical non-dispersive shallow water equations and their dispersive extension, the Serre equations \cite{kalisch2016mechanical}. The Serre equations in 2D modeling nonlinear dispersive water waves over a horizontal bed can be written as \cite{li2019cdg}
\begin{subequations} \label{nonlinearserre}
\begin{align}
\frac{\partial \xi}{\partial t} + \nabla \cdot \left(\xi \bar{\mathbf{u}}\right) &= 0, \label{nonlinearserre1} \\
\frac{\partial}{\partial t}\left(\xi \bar{\mathbf{u}}\right) + \nabla \cdot \left(\xi \bar{\mathbf{u}} \otimes \bar{\mathbf{u}}\right) + \nabla \left(\frac{1}{2} g \xi^2 + \frac{1}{3}\xi^3\left(2\left(\nabla \cdot \bar{\mathbf{u}}\right)^2-\frac{\partial}{\partial t}\left(\nabla \cdot \bar{\mathbf{u}}\right)-\nabla \cdot \left(\bar{\mathbf{u}}\left(\nabla \cdot \bar{\mathbf{u}}\right)\right)\right)\right) &= 0. \label{nonlinearserre2}
\end{align}
\end{subequations}
Here, $\xi=\xi(\mathbf{x},t)>0$ denotes the water depth, $\bar{\mathbf{u}}=\bar{\mathbf{u}}(\mathbf{x},t)$ is the depth-averaged horizontal velocity, $g>0$ is the constant gravitational acceleration, $\mathbf{x}=\left[x,y\right]^\top$ is the spatial variable, and $t \geq 0$ denotes time. The partial differential equations (PDEs) \eqref{nonlinearserre1} and \eqref{nonlinearserre2} represent the conservation of mass and momentum, respectively. As seen from \eqref{nonlinearserre2}, the momentum equation is highly nonlinear with mixed space-time and higher-order derivatives, making both analytical and numerical studies challenging. Moreover, in order to close the system and formulate a well-posed problem, the Serre equations \eqref{nonlinearserre} must be augmented with appropriate initial and boundary conditions (BCs).

Therefore, deriving BCs that yield a well-posed initial boundary
value problem (IBVP) at the continuous level is essential for
developing robust and high order accurate numerical methods
\cite{ghader2014revisiting, nordstrom2020number}, as well as for ensuring that the governing equations can reliably describe
the physical phenomena of interest in bounded domains. A notable example is the treatment of lateral BCs in ocean modeling, which is necessary to accurately simulate Kelvin waves and associated vortical motions \cite{hsieh1983free,beletsky1997numerical}. In other contexts, such as local weather prediction and regional atmospheric models \cite{ DaviesTerry2014, Baumhefner01011982,Caron2013}, boundary data derived from global models are often prescribed at the domain boundaries. Consequently, it is crucial that boundary closures for regional models yield well-posed IBVPs and substantially reduce boundary mismatch errors \cite{DaviesTerry2014, Caron2013}.

It is well known that well-posed BCs for symmetrizable hyperbolic systems can be derived by studying the characteristics \cite{Friedrichs1958,gustafsson1995time}. For dispersive wave equations such as the Serre equations, however, this theory of characteristics is not directly applicable \cite{dutykh2016modified}. Consequently, to the best of our knowledge, very few studies have considered non-periodic BCs for the Serre equations. Notable exceptions include absorbing BCs for specific time discretizations \cite{kazakova2020discrete, noelle2022class}, as well as some continuous analyses of boundary value problems for related dispersive equations \cite{audiard2012non, lannes2024general}. Furthermore, \cite{wiratama2025well} derived a class of well-posed BCs for the linearized Serre equations in one spatial dimension (1D). In this study, we extend their result at the continuous level to two space dimensions (2D). 

The aim of this work is to derive well-posed BCs for the linearized Serre equations in 2D. We consider specifically 2D bounded domains with geometrically complex and arbitrarily smooth boundaries and establish new results concerning the number and forms of well-posed BCs. The analysis proceeds in two steps. First, we determine the number of BCs required for well-posedness using the Laplace transform technique. Then, the energy method is used to obtain the forms of the BCs. Although a similar approach was used in one spatial dimension in \cite{wiratama2024stable}, we emphasize that the two dimensional Serre equations are not a straightforward extension of their one dimensional counterpart.

\section{Preliminaries and the Initial Value Problem}

Linearizing \eqref{nonlinearserre} about the constant water depth $H > 0$ and constant background velocity $\mathbf{U}=\left[U_1,U_2\right]^\top$ yields
\begin{align}\label{linearizedserre}
&\frac{\partial \mathbf{q}}{\partial t} + \mathrm{D} \mathbf{q}= \mathbf{0}, \quad \mathrm{D} \mathbf{q}:=
\begin{bmatrix}
    \mathbf{U} \cdot \nabla h + H(\nabla \cdot \mathbf{u}) \\
    (\mathbf{U} \cdot \nabla)\mathbf{u} + g\nabla h - \frac{1}{3}H^2\nabla \left( \nabla \cdot \frac{ \partial \mathbf{u}}{\partial t} + \nabla \cdot ((\nabla \cdot \mathbf{u})\mathbf{U})\right)
\end{bmatrix},
\end{align}
where $ \mathbf{q} = [h, \mathbf{u}^\top]^\top$ is the unknown solution vector, $h$ is the perturbed water depth, $\mathbf{u}=\left[u_1,u_2\right]^\top$ is the perturbed velocity, and the spatial variable $\mathbf{x}$ is in a smooth bounded domain $\Omega \subset \mathbb{R}^2$ with boundary $\partial\Omega$. We augment \eqref{linearizedserre} with a sufficiently smooth initial condition
 \begin{equation} \label{initcond}
     \mathbf{q}(\mathbf{x}, 0) = \mathbf{f}(\mathbf{x}), \quad \mathbf{x}\in \Omega, 
 \end{equation}
where $\mathbf{f}$ is compactly supported in $\Omega$.

For the subsequent analysis, we consider BCs of the form
\begin{align}\label{boundarycond}
    \mathcal{B}\mathbf{q} = \mathbf{d}, \quad \mathbf{x}\in \partial\Omega, \quad t\ge 0.
\end{align}
Here, $\mathbf{d}$ is the boundary data, and $\mathcal{B}$ is the boundary operator which imposes BCs on $\mathbf{q}$ along the boundary $\partial \Omega$. The primary objective of this study is
to determine $\mathcal{B}$ such that the IBVP
\eqref{linearizedserre}--\eqref{boundarycond} is well-posed. To simplify the analysis, we will consider homogeneous boundary data $\mathbf{d}=0$. However, with limited modifications, the analysis can be extended to non-homogeneous boundary data $\mathbf{d}\ne 0$.

Let the normal and tangential components of $\mathbf{u}$ and $\mathbf{U}$ on the boundary $\partial\Omega$ be given by $
u_n=\mathbf{u}\cdot\mathbf{n}$, $u_\tau=\mathbf{u}\cdot\boldsymbol{\tau}$, $U_n=\mathbf{U}\cdot\mathbf{n}$, $U_\tau=\mathbf{U}\cdot\boldsymbol{\tau}$, where $\mathbf{n}=\left[n_x,n_y\right]^\top$ and $\boldsymbol{\tau}=\left[-n_y,n_x\right]^\top$ are the outward unit normal and unit tangent vectors on $\partial \Omega$, respectively. The boundary $\partial \Omega$ can be partitioned into the inflow boundary $\partial\Omega_{\mathrm{in}} =\{\mathbf{x}\in\partial\Omega:U_n<0\}$, the outflow boundary $\partial\Omega_{\mathrm{out}} =\{\mathbf{x}\in\partial\Omega:U_n>0\}$, and the tangential-flow boundary $\partial\Omega_0 =\{\mathbf{x}\in\partial\Omega:U_n=0\}$. Furthermore, we denote the $L^2(\Omega)$ inner product and norm as
$(\mathbf{u},\mathbf{v})_\Omega = \int_\Omega \mathbf{u}\cdot\mathbf{v}\:d\mathbf{x}$ and $\|\mathbf{u}\|^2_{L^2(\Omega)} = (\mathbf{u},\mathbf{u})_\Omega$, respectively, where $\cdot$ is replaced by ordinary multiplication for scalar-valued functions. The energy associated with \eqref{linearizedserre} is then defined by
\begin{equation} \label{energy}
    E(t) = \frac{g}{2} \|h\|^2_{L^2(\Omega)} + \frac{H}{2} \|\mathbf{u}\|^2_{L^2(\Omega)} + \frac{H^3}{6} \|\nabla \cdot \mathbf{u} \|^2_{L^2(\Omega)}.
\end{equation}

We state below the definition of well-posedness used in this work.
\begin{definition}
The IBVP \eqref{linearizedserre}--\eqref{boundarycond} with homogeneous boundary data $\mathbf{d}=\mathbf{0}$ is well-posed if there is a unique solution satisfying the energy estimate
\begin{equation} \label{exponentialestimate}
    E(t) \le K e^{\alpha t} E(0), \quad \forall\,t\ge0,
\end{equation}
    for some real-valued constants $\alpha $ and $K >0$ that are independent of the initial conditions \eqref{initcond}, where $E(t)$ is  defined in \eqref{energy}.
\end{definition}
For the constant coefficients IVP  \eqref{linearizedserre}--\eqref{initcond}, Fourier analysis can be used to establish the existence of solutions \cite{gustafsson1995time}. However, for non-periodic domains, the introduction of BCs can compromise the existence or uniqueness of solutions and make the IBVP ill-posed. The well-posedness of the IBVP can be related to the semi-boundedness of the differential operator $\mathrm{D}$ defined in \eqref{linearizedserre} \footnote{The differential operator $\mathrm{D}$ defined in \eqref{linearizedserre} is maximally semi-bounded if it is semi-bounded in the function space $$\mathbb{V}=\left\{
\mathbf{q}(\cdot,t):\Omega\to\mathbb{R}^3
\;\middle|\;
E(t)<\infty,\quad
\mathcal{B}\mathbf{q}=0 \text{ on } \partial\Omega,
\quad \forall t\geq 0
\right\},$$
but not semi-bounded in any function space with fewer BCs.
}. We will focus on establishing energy stability estimates of the form \eqref{exponentialestimate} for the IBVP. The following lemma relates the rate of change of the energy to boundary terms.
\begin{lemma} \label{energyequationlemma}
The linear Serre equations \eqref{linearizedserre} satisfy the energy equation
\begin{equation}
    \frac{dE}{dt} = \int_{\partial\Omega}\operatorname{BT} \: dS,
\end{equation}
where the boundary term $\operatorname{BT}$ is given by
\begin{equation} \label{surfaceterm}
    \operatorname{BT}(h,\mathbf{u}, \mathbf{n}) =   \left(\frac{H^3}{3} \frac{\partial}{\partial t}\left( \nabla \cdot \mathbf{u}\right) + \frac{H^3}{3} \nabla \cdot \left((\nabla \cdot \mathbf{u})\mathbf{U} \right)  - gHh \right)u_n  - \left( g\frac{h^2}{2} + \frac{H}{2}|\mathbf{u}|^2 + \frac{H^3}{6} \left(\nabla \cdot \mathbf{u} \right)^2\right)U_n, \quad \mathbf{x}\in \partial\Omega.
\end{equation}
\end{lemma}
\begin{proof}
See Appendix \ref{prooflemma1}.
\end{proof}

\begin{remark}
    The argument presented here can be extended to smooth variable coefficients, yielding an energy estimate of the form \eqref{exponentialestimate} instead of conservation. Variable coefficients do not alter the results presented below concerning BCs, although they may introduce volume contributions that include source terms and lead to energy growth. Hence, we assume constant coefficients in the subsequent analysis for simplicity. 
\end{remark}
Note that by Lemma \ref{energyequationlemma}, $\mathrm{BT} \leq 0$ implies that the solutions are bounded in the energy norm, that is $E(t)\le E(0)$ for all $t\ge 0$. 
However, to ensure well-posedness we need to impose a minimal number of BCs such that $\mathrm{BT} \le 0$ \cite{gustafsson1995time,ghader2014revisiting,wiratama2025well,DURU2027115554}. First, we will determine the required number of BCs on a straight boundary and proceed to derive the forms of the BCs for a more general boundary.

\section{Number of BCs for Straight Boundaries} \label{section_num_bcs}

We perform the analysis locally in the half-space $\Omega=\{(x,y):x\geq0,\ y\in\mathbb{R}\}$. Since the normal component of the background velocity at $x=0$ is $U_n=\mathbf{U}\cdot\mathbf{n}=-U_1$, the inflow, outflow, and characteristic parts of the boundary correspond to $U_1>0$, $U_1<0$, and $U_1=0$, respectively. The analysis here is inspired by \cite{gustafsson1995time} and hinges on constructing general solutions of the IBVP \eqref{linearizedserre}--\eqref{boundarycond} with homogeneous boundary data in a Fourier-Laplace space.

To begin, we construct the modal solution $\mathbf{q} = \mathbf{q}_0e^{st + r x + i\omega_y y}$,  where $\mathbf{q}_0\in \mathbb{C}^3$ is the polarization vector, $r, s \in \mathbb{C}$ with $\operatorname{Re}(s) > 0$, and $\omega_y \in \mathbb{R}$ is the wavenumber in the $y$-direction. Inserting the modal solution into \eqref{linearizedserre} yields the nonlinear eigenvalue problem
$$\left(sI + \mathrm{D}(s, r, i\omega_y) \right) \mathbf{q}_0= \mathbf{0},$$ with the solvability condition $p(r):=\Big|\left(sI + \mathrm{D}(s, r, i\omega_y) \right)\Big|=0$ for nontrivial solutions. After some algebraic simplifications, the characteristic polynomial $p(r)$ is given by
{\small
\begin{equation} \label{charpoly1}
\begin{aligned}
p(r) &= -H^{2} U_n^{3} r^{5} + 3 H^{2} U_n^{2} r^{4} \tilde{s} + r^{3} \left(H^{2} U_n^{3} \omega_y^{2} - 3 H^{2} U_n \tilde{s}^{2} - 3 g H U_n + 3 U_n^{3}\right)  + r^{2} \left(- 3 H^{2} U_n^{2} \omega_y^{2} \tilde{s} + H^{2} \tilde{s}^{3} + 3 g H \tilde{s} - 9 U_n^{2} \tilde{s}\right) \\
&\quad + r \left( 3 H^{2} U_n \omega_y^{2} \tilde{s}^{2} + 3 g H U_n \omega_y^{2} + 9 U_n \tilde{s}^{2}\right) - 3 \tilde{s}^{3} - H^{2} \omega_y^{2} \tilde{s}^{3} - 3 g H \omega_y^{2} \tilde{s}.
\end{aligned}
\end{equation}
}%
Here, we have used the substitution $\tilde{s} = s - i\omega_yU_\tau$ to simplify the expression, where $U_\tau = \mathbf{U} \cdot \tau =-U_2$ at $x = 0$.

The roots $r$ of the characteristic polynomial $p(r)$ are crucial in determining the number of BCs prescribed at $x=0$. To be precise, the number of BCs at $x =0$ must correspond to the number of roots with  negative real parts, $\operatorname{Re}(r)<0$. Prescribing fewer BCs will yield an underdetermined linear system, whereas prescribing more BCs  will lead to an overdetermined linear system. These will, respectively, compromise the uniqueness and existence of bounded solutions and consequently render the IBVP ill-posed. Interested readers are referred to \cite{gustafsson1995time} for a more detailed discussions. We will characterize the roots of the characteristic polynomial $p(r)$ by considering the following two cases.

\subsection{Case $1$: $U_n \neq 0$}
 The lemmas below establish the signs of the real parts of the roots $r$ of \eqref{charpoly1} when $U_n\neq 0$ and $\operatorname{Re}(s)>0$. 

\begin{lemma} \label{polylemma1}
    Consider the polynomial \eqref{charpoly1} with $U_n \neq 0$. For all $s \in \mathbb{C}$ such that $\operatorname{Re}(s)>0$, the number of roots with positive (negative) real part is independent of $s$.
\end{lemma}
\begin{proof}
See Appendix \ref{prooflemma2}.
\end{proof}

\begin{lemma}
     Consider the polynomial \eqref{charpoly1} with $U_n \neq 0$. For all $s \in \mathbb{C}$ such that $\operatorname{Re}(s)>0$, there are four roots with negative real part and one root with positive real part if $U_n < 0$, and there is one root with negative real part and four roots with positive real part if $U_n > 0$.
\end{lemma}
\begin{proof}
Lemma \ref{polylemma1} implies that it suffices to consider $s \in \mathbb{R}$ with $s \gg 1$ to determine the signs of the roots. We first observe that the polynomial \eqref{charpoly1} can be factorized as $p(r) = \left(\tilde{s} - U_n r \right)q(r)$, where
{\small
\begin{align*}
&q(r) = \displaystyle H^{2} U_n^{2} r^{4} - 2 H^{2} U_n r^{3} \tilde{s} + r^{2} \left(- H^{2} U_n^{2} \omega_y^{2} + H^{2} \tilde{s}^{2} + 3 g H - 3 U_n^{2}\right) + r \left( 2 H^{2} U_n \omega_y^{2} \tilde{s} + 6 U_n \tilde{s}\right) - 3 \tilde{s}^{2} - H^{2} \omega_y^{2} \tilde{s}^{2} - 3 g H \omega_y^{2}. 
\end{align*}
}%
It follows that we have the obvious root $r_1 = \frac{\tilde{s}}{U_n} =  \frac{s - i\omega_yU_\tau}{U_n}$.
Applying the perturbation argument to $q$ with respect to $s$ yields the remaining roots
$$
r_{2} = \frac{\sqrt{H^2 \omega_y^2 + 3}}{H} + \mathcal{O}\left(\frac{1}{s^2}\right), \quad r_3 =-\frac{\sqrt{H^2 \omega_y^2 + 3}}{H} + \mathcal{O}\left(\frac{1}{s^2}\right), \quad r_{4,5} = \frac{s}{U_n} - i\left(\frac{\omega_y H U_\tau \mp \sqrt{3gH}}{HU_n}\right) + \mathcal{O}\left(\frac{1}{s^2}\right).
$$
Consequently, $\operatorname{Re}(r_2) > 0$ and $\operatorname{Re}(r_3) < 0$, while the real parts of $r_1$, $r_4$, and $r_5$ have the same sign as $U_n$. Therefore, there are four roots $r_1,r_3,r_4,r_5$ with negative real parts when $U_n<0$ and only $r_3$ when $U_n>0$.
\end{proof}

\subsection{Case $2$: $U_n = 0$}

Carrying out a similar analysis to that in the previous case leads to the characteristic polynomial $$p(r) = r^{2} \left(H^{2} \tilde{s}^{3} + 3 g H \tilde{s}\right) - 3 \tilde{s}^{3} - H^{2} \omega_y^{2} \tilde{s}^{3} - 3 g H \omega_y^{2} \tilde{s}.$$ The elementary quadratic formula implies that $p(r)$ has one root with positive real part and one root with negative real part. We state the first main result, which summarizes
the  number of BCs for the two cases, $U_n\neq 0$
and $U_n=0$.
\begin{theorem} \label{numbctheorem1}
Consider the linear Serre equation \eqref{linearizedserre} in the half-space $\Omega=\{(x,y):x\geq0,\ y\in\mathbb{R}\}$. 
 To ensure the existence and uniqueness of the bounded solution, four BCs at $x = 0$ are needed if $U_n < 0$, and one BC at $x = 0$ is needed if $U_n \ge 0$.
\end{theorem}

As a consequence of Theorem \ref{numbctheorem1}, we can immediately see from the boundary term \eqref{surfaceterm} that the following BCs are well-posed:
$$
\mathcal{B}\mathbf{q}=0, \quad \mathbf{x} \in \partial\Omega \iff \left\{u_n=0 \text{ on } \partial\Omega=\partial\Omega_{\mathrm{in}} \cup \partial\Omega_{\mathrm{in}} \cup \partial\Omega_{\mathrm{0}},\quad h=0,\quad u_\tau=0,\quad \nabla\cdot\mathbf{u}=0 \text{ on } \partial\Omega_{\mathrm{in}} \right\},
$$
and ensure $\operatorname{BT}\le 0$ for all $t\ge0$.
In the next section, we will generalize the result to arbitrary geometries and formulate additional well-posed BCs.

\section{Number and Forms of BCs for General Boundaries}

To obtain more general BCs in a bounded domain with geometrically complex and arbitrarily smooth boundaries, we recast the boundary term \eqref{surfaceterm} in matrix form as $ \operatorname{BT} = \mathbf{v}^\top A \mathbf{v}$, where $\mathbf{v} = \left[h, u_n, u_\tau, \nabla \cdot \mathbf{u}, \frac{\partial}{\partial t}(\nabla \cdot \mathbf{u}), \nabla \cdot \left((\nabla \cdot \mathbf{u)}\mathbf{U} \right)\right]^\top$ and the symmetric matrix A is defined by
\begin{equation}
A =
\begin{bmatrix}
-\frac{gU_n}{2} & -\frac{gH}{2} & 0 & 0 & 0 & 0\\
-\frac{gH}{2} & -\frac{HU_n}{2} & 0 & 0 & \frac{H^3}{6} & \frac{H^3}{6}\\
0 & 0 & -\frac{HU_n}{2} & 0 & 0 & 0\\
0 & 0 & 0 & -\frac{H^3U_n}{6} & 0 & 0\\
0 & \frac{H^3}{6} & 0 & 0 & 0 & 0\\
0 & \frac{H^3}{6} & 0 & 0 & 0 & 0
\end{bmatrix}.
\label{Amatrix}
\end{equation}
Performing the eigen-decomposition described in Appendix \ref{eigendecomposition} yields 
\begin{equation}\label{eq:bt}
\operatorname{BT} = \mathbf{v}^\top A\mathbf{v} = \mathbf{w}^\top\Lambda\mathbf{w} = \sum_{i=1}^6 \lambda_i w_i^2,
\end{equation}
where the eigenvalues are
\begin{equation}\label{eq:eigenvalues}
\begin{aligned}
\lambda_1 &= 0,\quad \lambda_2(\mathbf{n})=-\frac{H^3U_n}{6},\quad \lambda_3(\mathbf{n})=-\frac{HU_n}{2}, \quad \lambda_4(\mathbf{n}) = -\frac{gU_n}{2},\quad \lambda_5=-\frac{\sqrt{2}H^3}{6},\quad \lambda_6=\frac{\sqrt{2}H^3}{6},
\end{aligned}
\end{equation}
and the transformed variables are
\begin{equation}\label{w123456}
\begin{aligned}
w_1(\mathbf{u}) &= \frac{\partial}{\partial t}(\nabla\cdot\mathbf{u})-\nabla\cdot\left((\nabla\cdot\mathbf{u})\mathbf{U}\right), \qquad w_2(\mathbf{u})=\nabla\cdot\mathbf{u},\qquad w_3(\mathbf{u}, \mathbf{n}) = u_{\tau},\qquad w_4(h)=h,\\
w_5(h, \mathbf{u}, \mathbf{n}) &= \frac{-(3U_n+2\sqrt{2}H^2)u_n+2H^2\left(\frac{\partial}{\partial t}(\nabla\cdot\mathbf{u})+\nabla\cdot\left((\nabla\cdot\mathbf{u})\mathbf{U}\right)\right)-6gh}{4H^2},\\
w_6(h, \mathbf{u}, \mathbf{n}) &= \frac{-(3U_n-2\sqrt{2}H^2)u_n+2H^2\left(\frac{\partial}{\partial t}(\nabla\cdot\mathbf{u})+\nabla\cdot\left((\nabla\cdot\mathbf{u})\mathbf{U}\right)\right)-6gh}{4H^2}.
\end{aligned}
\end{equation}
Equation \eqref{eq:bt} provides a spectral decomposition of the boundary term.
In particular, the number of BCs must equal the number of positive eigenvalues of the boundary matrix $A$. As we will see below, this agrees with the required number of BCs for the well-posedness of the IBVP obtained from the modal analysis in Section \ref{section_num_bcs}. Specifically, we have
\begin{align*}
&U_n<0: \quad \lambda_2,\lambda_3,\lambda_4,\lambda_6>0,\qquad \lambda_5<0, &&\text{on } \partial\Omega_{\mathrm{in}},\\
&U_n>0: \quad \lambda_6>0,\qquad \lambda_2,\lambda_3,\lambda_4,\lambda_5<0, &&\text{on } \partial\Omega_{\mathrm{out}},\\
&U_n=0: \quad \lambda_2=\lambda_3=\lambda_4=0,\qquad \lambda_5<0,\qquad \lambda_6>0, &&\text{on } \partial\Omega_0.
\end{align*}
Thus, we need to prescribe four, one, and one BCs on $\partial \Omega_{\text{in}}$, $\partial \Omega_{\text{out}}$, and $\partial \Omega_0$, respectively. We set the general linear BCs
\begin{equation}
\mathcal{B}\mathbf{q}=\mathbf{0}, \quad \mathbf{x}\in\partial\Omega \iff
\left\{
\begin{aligned}
&w_2=\alpha_2w_5,\quad w_3=\alpha_3w_5,\quad w_4=\alpha_4w_5,\quad w_6=\alpha_5w_5 &&\text{on } \partial\Omega_{\mathrm{in}},\\
&w_6=\beta_2w_2+\beta_3w_3+\beta_4w_4+\beta_5w_5 &&\text{on } \partial\Omega_{\mathrm{out}},\\
&w_6=\gamma w_5 &&\text{on } \partial\Omega_0,
\end{aligned}
\right.
\label{boundaryconditions}
\end{equation}
where $w_j$ are defined in \eqref{w123456}. The boundary parameters $\alpha_j$ and $\beta_j$ for $j=2,3,4,5$, together with $\gamma$, must be chosen such that $\operatorname{BT}\leq 0$. 

\begin{lemma} \label{negativesemidefinite}
    Consider the symmetric matrix
    \begin{equation} \label{outflowmatrix}
        R = \operatorname{diag}(\lambda_2, \lambda_3,\lambda_4,\lambda_5) + \lambda_6\pmb{\beta}\pmb{\beta}^\top,
    \end{equation}
    where $\pmb{\beta} = \left[\beta_2,\beta_3,\beta_4,\beta_5\right]^{\top}$. On $\partial \Omega_{\mathrm{out}}$, this matrix is negative semidefinite if and only if $\frac{\beta_2^2}{\lambda_2}+\frac{\beta_3^2}{\lambda_3}+\frac{\beta_4^2}{\lambda_4}+\frac{\beta_5^2}{\lambda_5} + \frac{1}{\lambda_6}\geq0$.
\end{lemma}
\begin{proof}
    See Appendix \ref{prooflemma4}.
\end{proof}
We state our second main result in the following theorem, which establishes the well-posedness of the IBVP \eqref{linearizedserre}, \eqref{initcond}, and \eqref{boundaryconditions}.

\begin{theorem}
Consider the linear Serre equations \eqref{linearizedserre} subject to the initial data \eqref{initcond} and the BCs \eqref{boundaryconditions}. If the boundary parameters $\alpha_j$ and $\beta_j$ for $j=2,3,4,5$, and $\gamma$ are chosen such that $\lambda_2\alpha_2^2+\lambda_3\alpha_3^2+\lambda_4\alpha_4^2+\lambda_6\alpha_5^2+\lambda_5\leq 0$ on $\partial\Omega_{\mathrm{in}}$, $\frac{\beta_2^2}{\lambda_2}+\frac{\beta_3^2}{\lambda_3}+\frac{\beta_4^2}{\lambda_4}+\frac{\beta_5^2}{\lambda_5} + \frac{1}{\lambda_6}\geq0$ on $\partial\Omega_{\mathrm{out}}$, and $|\gamma| \leq 1$ on $\partial\Omega_0$, then the energy $E(t)$ defined in \eqref{energy} is bounded above by the energy of the initial data $E(0)$, that is, $E(t)\leq E(0)$ for all $t \geq 0$.
\end{theorem}
\begin{proof}
Applying the BCs \eqref{boundaryconditions} gives
\begin{equation*}
\int_{\partial\Omega}\operatorname{BT}\:dS =  \int_{\partial\Omega_{\mathrm{in}}}\left(\lambda_2\alpha_2^2+\lambda_3\alpha_3^2+\lambda_4\alpha_4^2+\lambda_6\alpha_5^2+\lambda_5\right)w_5^2\:dS +\int_{\partial\Omega_{\mathrm{out}}}\mathbf z^\top R\mathbf z\:dS+\frac{\sqrt{2}H^3}{6}\int_{\partial\Omega_0}(\gamma^2-1)w_5^2\:dS,
\end{equation*}
where $\mathbf z=\left[w_2,w_3,w_4,w_5\right]^{\top}$ and the matrix $R$ is defined in \eqref{outflowmatrix}. If $\lambda_2\alpha_2^2+\lambda_3\alpha_3^2+\lambda_4\alpha_4^2+\lambda_6\alpha_5^2+\lambda_5\leq 0$ on $\partial\Omega_{\mathrm{in}}$, $\frac{\beta_2^2}{\lambda_2}+\frac{\beta_3^2}{\lambda_3}+\frac{\beta_4^2}{\lambda_4}+\frac{\beta_5^2}{\lambda_5} + \frac{1}{\lambda_6}\geq0$ on $\partial\Omega_{\mathrm{out}}$, and $|\gamma| \leq 1$ on $\partial\Omega_0$, then Lemma \ref{negativesemidefinite} yields $\int_{\partial\Omega}\operatorname{BT}\:dS \leq 0$. Finally, using Lemma \ref{energyequationlemma} and integrating in time completes the proof.
\end{proof}

\section{Conclusion}

In this work, we have derived and analyzed a class of well-posed linear BCs for the linearized Serre equations in 2D. Future work includes extending the analysis to nonlinear systems and the development of stable high order numerical schemes for solving the resulting IBVPs. In particular, since the derived IBVP is provably energy stable, we anticipate that approximating the spatial derivatives with discrete operators that satisfy the summation by parts principle and imposing the BCs weakly, (see eg. \cite{wiratama2025well,wiratama2024stable,DURU2027115554}) will facilitate the derivation of high order accurate and provable energy stable semi-discrete approximations of the IBVP.

\appendix

\section{Proof of Lemma 1} \label{prooflemma1}

Left multiplying \eqref{linearizedserre} by $[gh, H\mathbf{u}^{\top}]$  integrating over $\Omega$, and applying integration by parts yields
\begin{align*}
\frac{d}{dt}\frac{g}{2}\|h\|_{L^2(\Omega)}^2+gH\inner{h}{\nabla\cdot\mathbf{u}} &=-\frac{g}{2}\int_{\partial\Omega}h^2U_n\:dS,\\
\frac{d}{dt}\left(\frac{H}{2}\|\mathbf{u}\|_{L^2(\Omega)}^2+\frac{H^3}{6}\|\nabla\cdot\mathbf{u}\|_{L^2(\Omega)}^2\right)-gH\inner{h}{\nabla\cdot\mathbf{u}} &=\int_{\partial\Omega}\left[\left(\frac{H^3}{3}\frac{\partial}{\partial t}(\nabla\cdot\mathbf{u})+\frac{H^3}{3}\nabla\cdot\left((\nabla\cdot\mathbf{u})\mathbf{U}\right)-gHh\right)u_n\right]\:dS\\
&\quad-\int_{\partial\Omega}\left[\left(\frac{H}{2}|\mathbf{u}|^2+\frac{H^3}{6}(\nabla\cdot\mathbf{u})^2\right)U_n\right]\:dS,
\end{align*}
where we have used the chain rule in time. Summing the two equations above gives the desired result.

\section{Proof of Lemma 2} \label{prooflemma2}

The considered polynomial is
\begin{equation}
\begin{aligned}
p(r) ={}& - H^{2} U_n^{3} r^{5} + 3 H^{2} U_n^{2} r^{4} \tilde{s} + r^{3} \left(H^{2} U_n^{3} \omega_y^{2} - 3 H^{2} U_n \tilde{s}^{2} - 3 g H U_n + 3 U_n^{3}\right) \\
&+ r^{2} \left(- 3 H^{2} U_n^{2} \omega_y^{2} \tilde{s} + H^{2} \tilde{s}^{3} + 3 g H \tilde{s} - 9 U_n^{2} \tilde{s}\right) \\
&+ r \left(3 H^{2} U_n \omega_y^{2} \tilde{s}^{2} + 3 g H U_n \omega_y^{2} + 9 U_n \tilde{s}^{2}\right) - 3 \tilde{s}^{3} - H^{2} \omega_y^{2} \tilde{s}^{3} - 3 g H \omega_y^{2} \tilde{s}.
\end{aligned}
\end{equation}%
where $\tilde{s} = s - i\omega_y U_\tau$ and $U_n \neq 0$. Let us write $\tilde{s} = \sigma + i \eta$, where $\sigma > 0$ and $\eta \in \mathbb{R}$. Substituting $r = i\xi$, where $\xi \in \mathbb{R}$, in the polynomial and setting the imaginary part equal to zero yields the following three solutions:
\begin{align}
\eta_1 &= U_n\xi, \\
\eta_{2,3} &= U_n\xi \pm \sqrt{\frac{3\left((H^2(\omega_y^2+\xi^2)+3)\sigma^2+gH(\omega_y^2+\xi^2)\right)}{H^2(\omega_y^2+\xi^2)+3}}.
\end{align}
The corresponding real parts are
\begin{align}
\operatorname{Re}\left(\left.p(i\xi)\right|_{\eta=\eta_1}\right) &= -\sigma\left((H^2(\omega_y^2+\xi^2)+3)\sigma^2+3gH(\omega_y^2+\xi^2)\right),\\
\operatorname{Re}\left(\left.p(i\xi)\right|_{\eta=\eta_{2,3}}\right) &= 2\sigma\left(4(H^2(\omega_y^2+\xi^2)+3)\sigma^2+3gH(\omega_y^2+\xi^2)\right).
\end{align}
These are non-zero since $\sigma > 0$, $g > 0$ and $H > 0$. Consequently, the polynomial $p$ has no purely imaginary roots for all $s \in \mathbb{C}$ such that $\operatorname{Re}(s) > 0$. Since the roots of a complex polynomial depend continuously on its coefficients, the number of roots with positive and negative real parts is independent of $s$.

\section{Eigen-decomposition} \label{eigendecomposition}

We aim to eigen-decompose the matrix 
\begin{equation}
A =
\begin{bmatrix}
-\frac{gU_n}{2} & -\frac{gH}{2} & 0 & 0 & 0 & 0\\
-\frac{gH}{2} & -\frac{HU_n}{2} & 0 & 0 & \frac{H^3}{6} & \frac{H^3}{6}\\
0 & 0 & -\frac{HU_n}{2} & 0 & 0 & 0\\
0 & 0 & 0 & -\frac{H^3U_n}{6} & 0 & 0\\
0 & \frac{H^3}{6} & 0 & 0 & 0 & 0\\
0 & \frac{H^3}{6} & 0 & 0 & 0 & 0
\end{bmatrix},
\end{equation}
which is the symmetric matrix in the surface term $\operatorname{ST} = \mathbf{v}^\top A \mathbf{v}$, where 
$\mathbf{v} = \left[h, u_n, u_\tau, \nabla \cdot \mathbf{u}, \frac{\partial}{\partial t}(\nabla \cdot \mathbf{u}), \nabla \cdot \left((\nabla \cdot \mathbf{u)}\mathbf{U} \right)\right]^\top$. We first transform $A$ as follows:
\[
PAP^{\top}
=
\begin{bmatrix}
-\dfrac{gU_n}{2} & 0 & 0 & 0 & 0 & 0 \\
0 & 0 & 0 & 0 & \dfrac{H^3}{6} & \dfrac{H^3}{6} \\
0 & 0 & -\dfrac{HU_n}{2} & 0 & 0 & 0 \\
0 & 0 & 0 & -\dfrac{H^3U_n}{6} & 0 & 0 \\
0 & \dfrac{H^3}{6} & 0 & 0 & 0 & 0 \\
0 & \dfrac{H^3}{6} & 0 & 0 & 0 & 0
\end{bmatrix},
\qquad \text{where} \qquad
P
=
\begin{bmatrix}
1 & 0 & 0 & 0 & \dfrac{3g}{H^2} & 0 \\
0 & 1 & 0 & 0 & \dfrac{3U_n}{2H^2} & 0 \\
0 & 0 & 1 & 0 & 0 & 0 \\
0 & 0 & 0 & 1 & 0 & 0 \\
0 & 0 & 0 & 0 & 1 & 0 \\
0 & 0 & 0 & 0 & 0 & 1
\end{bmatrix}.
\]
Then, applying the eigenvalue decomposition to
$PAP^{\top}$ yields
\[
PAP^{\top}
=Q\Lambda Q^{\top},
\]
where $\Lambda=\operatorname{diag}
\left(\lambda_1,\lambda_2(\mathbf{n}),\lambda_3(\mathbf{n}),
\lambda_4(\mathbf{n}),\lambda_5,\lambda_6\right)$ is the diagonal eigenvalue matrix with eigenvalues
\[
\lambda_1=0,
\qquad
\lambda_2(\mathbf{n})=-\frac{H^3U_n}{6},
\qquad
\lambda_3(\mathbf{n})=-\frac{HU_n}{2},
\]
\[
\lambda_4(\mathbf{n})=-\frac{gU_n}{2},
\qquad
\lambda_5=-\frac{\sqrt{2}H^3}{6},
\qquad
\lambda_6=\frac{\sqrt{2}H^3}{6}.
\]
Here, $Q$ is the orthogonal matrix containing the corresponding
eigenvectors. Using the obtained decomposition, the surface term can be
rewritten as
\[
\operatorname{ST} =\mathbf{v}^\top A \mathbf{v}
=\mathbf{w}^{\top}\Lambda\mathbf{w}
=\sum_{i=1}^{6}\lambda_iw_i^2,
\]
where $\mathbf{w}=\left(P^{-1}Q\right)^{\top}\mathbf{v}$.

\section{Proof of Lemma 4} \label{prooflemma4}

The matrix considered in Lemma 4 is $R = \operatorname{diag}(\lambda_2, \lambda_3, \lambda_4, \lambda_5) + \lambda_6 \pmb{\beta} \pmb{\beta}^\top$, where $\pmb{\beta} = [\beta_2,\beta_3,\beta_4,\beta_5]^{\top}$. Recall that on the outflow boundary $\partial \Omega_{\mathrm{out}}$, we have $\lambda_6>0$ and  $\lambda_2,\lambda_3,\lambda_4,\lambda_5<0$. It follows that for all $\mathbf z=[z_2,z_3,z_4,z_5]^{\top} \in \mathbb{R}^4$, we obtain
\begin{align*}
    \mathbf{z}^\top R \mathbf{z} &= \sum_{i=2}^5\lambda_i z_i^2 + \lambda_6 \left(\sum_{i=2}^5\frac{\beta_i}{\sqrt{-\lambda_i}}\sqrt{-\lambda_i}z_i \right)^2 \\
    &\leq \sum_{i=2}^5\lambda_iz_i^2 + \lambda_6 \left(\sum_{i=2}^5 \frac{\beta_i^2}{\lambda_i} \right)\left(\sum_{i=2}^5 \lambda_i z_i^2 \right) \\
    &= \lambda_6\left(\frac{1}{\lambda_6} + \sum_{i=2}^5 \frac{\beta_i^2}{\lambda_i} \right)\left(\sum_{i=2}^5 \lambda_i z_i^2 \right),
\end{align*}
where the Cauchy-Schwarz inequality has been used. Since $\sum_{i=2}^5 \lambda_i z_i^2 \leq 0$, the condition $\frac{\beta_2^2}{\lambda_2}+\frac{\beta_3^2}{\lambda_3}+\frac{\beta_4^2}{\lambda_4}+\frac{\beta_5^2}{\lambda_5} + \frac{1}{\lambda_6}\geq0$ yields $\mathbf{z}^\top R \mathbf{z} \leq 0$. The converse can be easily shown by substituting $z_i = -\frac{\beta_i}{\lambda_i}$ for $i = 2,3,4,5$ in $\mathbf{z}^\top R \mathbf{z}$.

\bibliographystyle{unsrtnat}
\bibliography{references}

\end{document}